\documentclass[a4paper]{amsart}
\usepackage{fullpage}
\usepackage{amsmath,amssymb,mathtools}
\usepackage[T1]{fontenc}
\usepackage{lmodern}
\usepackage{microtype}
\usepackage[hypertexnames=false]{hyperref}
\usepackage{doi}
\hypersetup{colorlinks=true,linkcolor=blue,citecolor=blue,urlcolor=blue}

\theoremstyle{plain}
\newtheorem{lem}{Lemma}[section]

\theoremstyle{definition}
\newtheorem{conjecture}[lem]{Conjecture}

\newcommand{\per}{\operatorname{per}}
\newcommand{\E}{\mathbb E}
\newcommand{\Prob}{\mathbb P}
\newcommand{\C}{\mathbb C}
\newcommand{\tr}{\operatorname{tr}}
\newcommand{\norm}[1]{\lVert#1\rVert}

\numberwithin{equation}{section}
\allowdisplaybreaks[2]
\title[A solution to Chollet's permanent conjecture]{A solution to Chollet's permanent conjecture}
\author{Teng Zhang}
\address{School of Mathematics and Statistics, Xi'an Jiaotong University,
Xi'an 710049, P.R. China}
\date{\today}

\begin{document}
\begin{abstract}
Chollet's permanent conjecture asserts that for any two $n\times n$ complex Hermitian positive semidefinite matrices $A$ and $B$, one has $\per(A\circ B)\leq \per A\,\per B$, where $\circ$ denotes the Hadamard product. In this paper, we prove the conjecture. The proof combines the complex Gaussian moment representation of permanents with an entropy inequality of Anari and Rezaei. By deriving bounds on the marginal probabilities of a random permutation associated with a minimal counterexample, we reduce the conjecture to a family of scalar inequalities, which we establish by elementary analytic methods.
\end{abstract}
\maketitle

\section{Introduction}

Let $\mathbb M_n$ denote the space of all $n\times n$ complex
matrices and $\mathbb P_n$ the cone of Hermitian positive
semidefinite matrices in $\mathbb M_n$.
For $A=(a_{ij})\in\mathbb M_n$, its permanent is defined by
\[
    \per A=\sum_{\sigma\in S_n}\prod_{i=1}^n a_{i,\sigma(i)},
\]
where $S_n$ is the symmetric group on $[n]=\{1,\ldots,n\}$.
For $A=(a_{ij}), B=(b_{ij})\in\mathbb M_n$, their Hadamard product
is defined by $A\circ B=(a_{ij}b_{ij})$.
By the Schur product theorem (see~\cite[\S~7.5]{Zha26}), $A\circ B\in\mathbb P_n$
whenever $A,B\in\mathbb P_n$.

A classical inequality of Oppenheim \cite{Opp30} asserts that
for $A,B\in\mathbb P_n$,
\begin{equation}\label{eq:oppenheim}
    \det(A\circ B)\geq\det A\prod_{i=1}^n b_{ii}.
\end{equation}
In particular, Hadamard's inequality (see \cite[\S~7.4]{Zha26}) gives
\begin{equation}\label{eq:oppenheim-hadamard}
    \det(A\circ B)\geq\det A\det B.
\end{equation}
Many determinantal inequalities have permanental analogues
with the inequality reversed. For example, Fischer's inequality
\cite{Fis08} and Lieb's inequality \cite{Lieb66} assert that
if $A=\left(\begin{smallmatrix} X&Y\\Y^*&Z\end{smallmatrix}\right)
\in\mathbb P_n$ with $X\in\mathbb P_k$ and
$Z\in\mathbb P_{n-k}$ for some $1\leq k<n$, then
\begin{equation}\label{eq:fischer-lieb}
    \det A\leq\det X\det Z
    \qquad\text{and}\qquad
    \per A\geq\per X\,\per Z,
\end{equation}
respectively.

In 1982, Chollet \cite{Cho82} proposed the following permanental
analogue of \eqref{eq:oppenheim-hadamard};
see also \cite[Conjecture~30]{Minc83}.

\begin{conjecture}[Chollet]\label{conj}
For any $A,B\in\mathbb P_n$, one has
\begin{equation}\label{eq:chollet}
    \per(A\circ B)\leq\per A\,\per B.
\end{equation}
\end{conjecture}

Bapat and Sunder \cite{BS85} asked whether the following
stronger inequality, a permanental analogue of \eqref{eq:oppenheim},
holds:
\begin{equation}\label{eq:bapat-sunder}
    \per(A\circ B)\leq\per A\prod_{i=1}^n b_{ii}
    \qquad(A,B\in\mathbb P_n).
\end{equation}
By iterating the permanent inequality in \eqref{eq:fischer-lieb},
we obtain $\per B\geq\prod_{i=1}^n b_{ii}$. Hence
\eqref{eq:bapat-sunder} would imply \eqref{eq:chollet}.
However, Drury \cite{Dru16} gave a counterexample to
\eqref{eq:bapat-sunder}.
Soules' permanent-on-top conjecture, which would have implied
\eqref{eq:bapat-sunder}, was also disproved 
by Shchesnovich \cite{Shc16}.

The case $n=3$ of Conjecture~\ref{conj} can be deduced from
the work of Bapat and Sunder \cite{BS86} on Soules'
permanent-on-top conjecture; see also \cite{GH87}.
Zhang \cite{Zha13} developed an analytic approach based on
the structure of maximizing correlation matrices.
The case $n=4$ was settled for real matrices by Hutchinson
\cite{Hut21} and subsequently for complex matrices by
Rodtes \cite{Rod24}.
Sa-nguansin and Rodtes \cite{SR25} established the conjecture
for correlation matrices whose off-diagonal entries lie
in certain annuli, as well as for correlation matrices
of order five that are permutation similar to ridge matrices.
In 2026, Pant and Singh \cite{PS26} studied matrices with
bipartite support and several classes of graph Laplacians.
Zeng, Liu and Ratnavelu \cite{ZLR26} reported sharp quantitative
inequalities for real correlation matrices of order five
and rank at most two, and for certain families of rank-three
correlation matrices.
Li, Zhao and Luo \cite{LZL26} reported a proof of the conjecture
for $n\leq6$.
Ma \cite{Ma26} reported computer-assisted quantitative bounds
for matrices of rank at most four and order at least ten,
as well as for a class of correlation matrices of order nine.
Y.~Zhang \cite{YZ26} reported a stronger inequality for the
Laplacian of every finite simple graph.
Lavi \cite{Lav26} proposed a quadratic inequality involving
irreducible characters of $S_n$ that implies Chollet's conjecture
and reported a proof for $n\leq5$.
McBee \cite{McB26} reported a proof of Chollet's conjecture
for $n\leq10$.

Very recently, Liu \cite{Liu26} claimed a proof of the conjecture
in full generality. However, Liu's manuscript spans 308 pages
and relies heavily on computer-assisted arguments.

In this paper, we establish Conjecture~\ref{conj} by an approach
different from Liu's that requires no computer assistance.

\subsection{Overview of the proof}\label{sec:overview}

Let $\mathbb C_n$ denote the set of correlation matrices in
$\mathbb P_n$, namely,
\[
    \mathbb C_n=\{A=(a_{ij})\in\mathbb P_n:
    a_{ii}=1,\ 1\leq i\leq n\}.
\]
We first reduce Conjecture~\ref{conj} to an inequality
for correlation matrices.

\begin{lem}\label{lem:reduction}
Conjecture~\ref{conj} is equivalent to the assertion that
\begin{equation}\label{eq:self}
    \per(A\circ\overline A)\leq(\per A)^2
    \qquad(A\in\mathbb C_n).
\end{equation}
\end{lem}

\begin{proof}
Suppose that \eqref{eq:self} holds for every $A\in\mathbb C_n$.
We first show that \eqref{eq:self} holds for every
$A=(a_{ij})\in\mathbb P_n$.

If $a_{ii}=0$ for some $i\in[n]$, then
$|a_{ij}|^2\leq a_{ii}a_{jj}=0$ for every $j\in[n]$.
Thus the $i$th row and column of $A$ vanish, and both
sides of \eqref{eq:self} are zero.

Assume now that $a_{ii}>0$ for every $i\in[n]$ and set
$D=\operatorname{diag}(a_{11}^{-1/2},\ldots,a_{nn}^{-1/2})$.
Since $DAD\in\mathbb P_n$ and
$(DAD)_{ij}=a_{ij}/\sqrt{a_{ii}a_{jj}}$, we have
$DAD\in\mathbb C_n$.
By the definition of the permanent,
\[
    \per(DAD)=\frac{\per A}{\prod_{i=1}^n a_{ii}},
    \qquad
    \per((DAD)\circ\overline{DAD})
    =\frac{\per(A\circ\overline A)}
    {\prod_{i=1}^n a_{ii}^2}.
\]
Applying \eqref{eq:self} to $DAD$ and multiplying both
sides by $\prod_{i=1}^n a_{ii}^2$, we obtain
$\per(A\circ\overline A)\leq(\per A)^2$.

As observed by Chollet \cite{Cho82}, applying the
Cauchy--Schwarz inequality to the permutation expansion
of $\per(A\circ B)$ gives
\begin{equation}\label{eq:chollet-cs}
    |\per(A\circ B)|
    \leq\bigl(\per(A\circ\overline A)
    \per(B\circ\overline B)\bigr)^{1/2}
    \qquad(A,B\in\mathbb P_n).
\end{equation}
Since $\per A\geq\prod_{i=1}^n a_{ii}\geq0$
for every $A\in\mathbb P_n$ by repeated application of
\eqref{eq:fischer-lieb}, it follows from \eqref{eq:self} and
\eqref{eq:chollet-cs} that
$|\per(A\circ B)|\leq\per A\,\per B$.
As $A\circ B\in\mathbb P_n$ by the Schur product theorem,
we obtain \eqref{eq:chollet}.

Conversely, taking $B=\overline A$ in \eqref{eq:chollet}
gives \eqref{eq:self}, since $\overline A\in\mathbb P_n$
and $\per\overline A=\overline{\per A}=\per A$.
\end{proof}

Suppose that \eqref{eq:self} fails, and let
$A=(a_{ij})\in\mathbb C_n$ be a counterexample of least
order $n$. Clearly, $n\geq2$, since \eqref{eq:self}
holds with equality for $n=1$.
Set $C=A\circ\overline A=(c_{ij})$.
By the Schur product theorem, $C\in\mathbb C_n$.
Moreover, $c_{ij}=|a_{ij}|^2\leq a_{ii}a_{jj}=1$
for all $i,j\in[n]$.
Since $\per A\geq1$ by repeated application of \eqref{eq:fischer-lieb},
the choice of $A$ gives
\begin{equation}\label{eq:counterexample}
    \log\per C>2\log\per A.
\end{equation}

The minimality of $n$ implies that every row of $C$
contains at least one positive off-diagonal entry.
Indeed, if $c_{ij}=0$ for all $j\ne i$ for some $i\in[n]$,
then $a_{ij}=a_{ji}=0$ for all $j\ne i$.
After a simultaneous permutation of rows and columns,
we may write $A=[1]\oplus A'$ with $A'\in\mathbb C_{n-1}$.
By the multiplicativity of the permanent under direct sums,
$\per A=\per A'$ and
$\per(A\circ\overline A)=\per(A'\circ\overline{A'})$.
Hence $A'$ also violates \eqref{eq:self}, contrary to
the minimality of $n$.

We now associate a probability distribution on $S_n$ with
the matrix $C$.
Since $C$ has nonnegative entries and $c_{ii}=1$
for every $i\in[n]$, we have $\per C\geq1$.
Define a random permutation $\sigma\in S_n$ by
\begin{equation}\label{eq:permutation-law}
    \Prob(\sigma=\pi)
    =\frac{\prod_{i=1}^n c_{i,\pi(i)}}{\per C},
    \qquad \pi\in S_n.
\end{equation}
For $i,j\in[n]$, let $p_{ij}=\Prob(\sigma(i)=j)$ and
$m_i=\Prob(\sigma(i)\ne i)=1-p_{ii}$.
The matrix $P=(p_{ij})$ is doubly stochastic, since it is
the expectation of the permutation matrix of $\sigma$.
In particular, $m_i=\sum_{j\ne i}p_{ij}$ for every $i\in[n]$.

By the symmetry of $C$, the permutations $\sigma$ and
$\sigma^{-1}$ have the same distribution.
Hence
$p_{ij}=\Prob(\sigma^{-1}(i)=j)=\Prob(\sigma(j)=i)=p_{ji}$.
The identity permutation has probability $1/\per C>0$,
so $p_{ii}>0$ for every $i\in[n]$.
For distinct $i,j\in[n]$, the transposition $(i\,j)$
has probability $c_{ij}^2/\per C$.
Consequently, $p_{ij}\geq c_{ij}^2/\per C$.
On the other hand, if $c_{ij}=0$, then every permutation
$\pi$ satisfying $\pi(i)=j$ has probability zero by
\eqref{eq:permutation-law}. We therefore have
\begin{equation}\label{eq:marginal-support}
    p_{ij}=p_{ji},\qquad
    p_{ij}>0\ \Longleftrightarrow\ c_{ij}>0
    \qquad(i,j\in[n]).
\end{equation}
Since every row of $C$ contains a positive off-diagonal
entry, it follows from \eqref{eq:marginal-support} that
\begin{equation}\label{eq:m-properties}
    0<m_i=\sum_{j\ne i}p_{ij}<1
    \qquad(i\in[n]).
\end{equation}

For any nonnegative matrix $C\in\mathbb M_n$ with $\per C>0$,
formula \eqref{eq:permutation-law} defines a probability
distribution on $S_n$. We use the notation $p_{ij}$ and $m_i$
for the associated marginal probabilities.
If $C$ is symmetric with all diagonal entries equal to one,
then \eqref{eq:marginal-support} holds by \eqref{eq:permutation-law}. If every row of $C$ also
contains a positive off-diagonal entry, then
\eqref{eq:m-properties} holds.

We shall compare $\log\per C$ and $2\log\per A$
by means of a common set of positive parameters.
For $r>0$, let $x=x(r)$ be the unique positive solution of
$r=x^2/(1+x)$, and put $u(r)=x(r)/(1+r)$.
Throughout the proof, we fix $\lambda=21/20$.
The following lemma relates the marginal probabilities
of $\sigma$ to the entries of $C$.

\begin{lem}\label{lem:marginals}
Let $A\in\mathbb C_n$ be a counterexample of least
order $n$ to \eqref{eq:self}, and set
$C=A\circ\overline A=(c_{ij})$.
Let $p_{ij}=\Prob(\sigma(i)=j)$ and $m_i=1-p_{ii}$,
where $\sigma$ has distribution \eqref{eq:permutation-law}.
There exist positive numbers $r_1,\ldots,r_n$ such that,
writing $u_i=u(r_i)$, we have
\begin{align}
    r_i u_i
    &=\sum_{j\ne i}c_{ij}u_j
    \qquad(i\in[n]),
    \label{eq:balance}\\
    m_i
    &\leq\frac{r_i^2}{1+r_i^2}
    \qquad(r_i\leq2),
    \label{eq:marginal}\\
    p_{ij}
    &<\sqrt{m_i}\min\left(\frac12,\frac{r_i}{r_i+\lambda}\right)
    \qquad(i\ne j).
    \label{eq:cap}
\end{align}
\end{lem}

The proof of Lemma~\ref{lem:marginals} is given in Section~\ref{sec:reduction}.

The parameters $r_1,\ldots,r_n$ in Lemma~\ref{lem:marginals}
allow us to compare $\log\per C$ and $2\log\per A$ with
the same sum of scalar quantities.
Let $D(x)=x-\log(1+x)$ and define
\begin{equation}\label{eq:gdef}
    g(r)=2\left(
    \frac{r}{1+r}D(x)
    -\int_0^x\frac{t^2}{(1+t)^2}
    e^{-1/[t(1+t)]}\,dt
    \right),\qquad x=x(r).
\end{equation}
Since $x(r)\to0$ as $r\downarrow0$, the function $g$
extends continuously to $[0,\infty)$ by setting $g(0)=0$.
All logarithms are natural.

We first derive a lower bound for $2\log\per A$
from the representation of the permanent as a complex
Gaussian moment and a change of Gaussian covariance.
The lower bound requires only the balance equation
\eqref{eq:balance}, not the marginal probability bounds
\eqref{eq:marginal} and \eqref{eq:cap}.

\begin{lem}\label{lem:gaussian}
Let $A\in\mathbb C_n$ and
$C=A\circ\overline A=(c_{ij})$.
If $r_1,\ldots,r_n$ are positive numbers satisfying
\eqref{eq:balance} with $u_i=u(r_i)$, then
\begin{equation}\label{eq:gaussian-lower}
    2\log\per A\geq\sum_{i=1}^n g(r_i).
\end{equation}
\end{lem}

The proof of Lemma~\ref{lem:gaussian} is given in Section~\ref{sec:gaussian}.

For the upper bound on $\log\per C$, we use the entropy
inequality of Anari and Rezaei \cite{AR25}, together with
\eqref{eq:balance}--\eqref{eq:cap}.
The random-order argument underlying the entropy inequality
originates in Radhakrishnan's proof of Br\'egman's theorem
\cite{Rad97}.
Unlike Lemma~\ref{lem:gaussian}, the upper bound does not
require $C$ to be positive semidefinite.

\begin{lem}\label{lem:upper}
Let $C=(c_{ij})\in\mathbb M_n$ be symmetric and nonnegative
with $c_{ii}=1$ for every $i\in[n]$.
Let $p_{ij}=\Prob(\sigma(i)=j)$ and $m_i=1-p_{ii}$,
where $\sigma$ has distribution \eqref{eq:permutation-law}.
Assume that $0<m_i<1$ for every $i\in[n]$.
If $r_1,\ldots,r_n$ are positive numbers satisfying
\eqref{eq:balance}--\eqref{eq:cap} with $u_i=u(r_i)$, then
\begin{equation}\label{eq:entropy-upper}
    \log\per C<\sum_{i=1}^n g(r_i).
\end{equation}
\end{lem}

The proof of Lemma~\ref{lem:upper} is given in Section~\ref{sec:entropy}.

The balance equation \eqref{eq:balance} allows us to
express the entropy bound for $\log\per C$ in terms of
$r_i$ and the marginal probabilities in the $i$th row of $P$.
Using \eqref{eq:marginal} and \eqref{eq:cap}, we then
reduce the proof of \eqref{eq:entropy-upper} to a scalar
inequality involving $g$ and the binary entropy function.
The scalar inequality is independent of the matrix order $n$.

\begin{proof}[Proof of Conjecture~\ref{conj}]
Suppose that \eqref{eq:self} fails, and let $A\in\mathbb C_n$
be a counterexample of least order $n$.
Set $C=A\circ\overline A$.
By Lemma~\ref{lem:marginals}, there exist positive numbers
$r_1,\ldots,r_n$ satisfying
\eqref{eq:balance}--\eqref{eq:cap}.
Since \eqref{eq:m-properties} holds, we may apply
Lemmas~\ref{lem:gaussian} and \ref{lem:upper} to obtain
\[
    \log\per C
    <\sum_{i=1}^n g(r_i)
    \leq2\log\per A,
\]
which contradicts \eqref{eq:counterexample}.
Hence \eqref{eq:self} holds for every $A\in\mathbb C_n$.
The conclusion follows from Lemma~\ref{lem:reduction}.
\end{proof}

\subsection{Organization of the paper}

Section~\ref{sec:reduction} establishes the necessary conditions
for a minimal counterexample and proves Lemma~\ref{lem:marginals}.
Sections~\ref{sec:gaussian} and \ref{sec:entropy} are devoted to
the Gaussian lower bound in Lemma~\ref{lem:gaussian} and the
entropy upper bound in Lemma~\ref{lem:upper}, respectively.
Appendix~\ref{sec:aux} contains the auxiliary estimates for
the weight function and the Gaussian integrals, while
Appendices~\ref{sec:scalarentropy} and \ref{sec:scalargaussian}
establish the scalar inequalities needed to compare the
entropy upper bound with the Gaussian lower bound.

\subsection{Acknowledgments and AI tools disclosure.}

The author is grateful to Professor Fuzhen Zhang for valuable
discussions and insightful suggestions.

This work was supported by the China Scholarship Council.

ChatGPT was used for English-language editing and proofreading,
as well as for exploring possible approaches to the problem.
The main ideas underlying the proof were suggested by ChatGPT.
The author subsequently refined and simplified the arguments,
carefully verified the mathematical details, and wrote the
manuscript. The author takes full responsibility for the
mathematical content and correctness of the paper.

\section{Necessary conditions for a minimal counterexample}
\label{sec:reduction}

For $I\subseteq[n]$, write $I^c=[n]\setminus I$ and denote by
$A[-I]$ the principal submatrix of $A$ obtained by deleting
the rows and columns indexed by $I$. For $i,j\in[n]$, denote
by $A(i\mid j)$ the submatrix obtained by deleting row $i$
and column $j$. We adopt the convention $\per\varnothing:=1$.

We begin with the complex Gaussian version of Wick's formula.

\begin{lem}[{\cite[Theorem~1, Eq.~(8)]{FPR19}}]\label{lem:wick}
Let $L_1,\ldots,L_k$ and $M_1,\ldots,M_k$ be complex linear
functions on $\C^d$, equipped with the standard complex
Gaussian measure. The coordinates are independent, each
with density $\pi^{-1}e^{-|z|^2}$ with respect to planar
Lebesgue measure. Let $G=(G_{ij})$ be the matrix defined by
$G_{ij}=\E[L_i\overline{M_j}]$. Then
\begin{equation}\label{eq:wick-formula}
    \E\left[\prod_{i=1}^k L_i\,
    \overline{\prod_{j=1}^k M_j}\right]=\per G.
\end{equation}
\end{lem}

Formula \eqref{eq:wick-formula} remains valid when the joint
covariance matrix of $(L_1,\ldots,L_k,M_1,\ldots,M_k)$ is
singular. Indeed, add to each of the $2k$ components an independent
standard complex Gaussian variable multiplied by $\varepsilon>0$,
with all the added variables independent of the original vector.
The resulting joint covariance matrix is positive definite.
Apply Wick's formula \eqref{eq:wick-formula} to the resulting
nondegenerate Gaussian vector and let $\varepsilon\downarrow0$.
Both sides of \eqref{eq:wick-formula} converge by expanding
the finite products and using the continuity of the permanent
in its entries.

In particular, for $G\in\mathbb P_k$, choosing
$L_1,\ldots,L_k$ such that $G_{ij}=\E[L_i\overline{L_j}]$
and taking $M_i=L_i$ in \eqref{eq:wick-formula} gives
\[
    \per G=\E\prod_{i=1}^k|L_i|^2.
\]

By the minimality of $n$, inequality \eqref{eq:self}
holds for every nonempty proper principal submatrix of a
counterexample of least order $n$. We use the permanent inequality in
\eqref{eq:fischer-lieb} and Wick's formula \eqref{eq:wick-formula}
to obtain the following bounds on the marginal probabilities of $\sigma$.

\begin{lem}\label{lem:minors}
Let $A\in\mathbb C_n$ be a counterexample of least order
$n$ to \eqref{eq:self}, and set
$C=A\circ\overline A=(c_{ij})$.
Let $p_{ij}=\Prob(\sigma(i)=j)$ and $m_i=1-p_{ii}$,
where $\sigma$ has distribution \eqref{eq:permutation-law}.
For distinct $i,j\in[n]$, one has
\begin{align}
    p_{ij}^2
    &\leq c_{ij}^2
    \min\{m_i(1-m_j),m_j(1-m_i)\},
    \label{eq:minor}\\
    p_{ij}
    &<\frac{c_{ij}\sqrt{m_i}}{1+c_{ij}}
    \qquad(c_{ij}>0),
    \label{eq:basiccap}\\
    m_i+m_j-2p_{ij}
    &>\frac{2c_{ij}}{(1+c_{ij})^2}.
    \label{eq:exit}
\end{align}
\end{lem}

\begin{proof}
Fix distinct $i,j\in[n]$ and put
$\delta=\per C[-\{i,j\}]/\per C$.
Since $A\in\mathbb C_n$, the permanent of the
principal submatrix of $A$ indexed by $\{i,j\}$ is
$1+|a_{ij}|^2=1+c_{ij}$. By applying the permanent inequality
in \eqref{eq:fischer-lieb} to the principal submatrix indexed by
$\{i,j\}$ and its complement, we obtain
\[
    \per A\geq(1+c_{ij})\per A[-\{i,j\}].
\]
Moreover, by the minimality of $n$,
$\per C[-\{i,j\}]\leq(\per A[-\{i,j\}])^2$.
Both inequalities also hold when $n=2$ by the convention
$\per\varnothing=1$.
Since $\per C>(\per A)^2$ by \eqref{eq:counterexample},
we obtain
\begin{equation}\label{eq:delta}
    \delta
    \leq\frac{(\per A[-\{i,j\}])^2}{\per C}
    <\frac1{(1+c_{ij})^2}.
\end{equation}

Since $C\in\mathbb C_n$, we may choose complex linear
functions $L_1,\ldots,L_n$ on $\C^n$, equipped with
the standard complex Gaussian measure, such that
$\E[L_k\overline{L_\ell}]=c_{k\ell}$ for all
$k,\ell\in[n]$. In particular, $\E|L_k|^2=1$.
Set $F=\prod_{k\in[n]\setminus\{i,j\}}L_k$.
We equip the space of holomorphic polynomials with
the inner product $\langle H,K\rangle=\E[H\overline K]$
and the associated norm $\norm H=(\E|H|^2)^{1/2}$.

Let $\partial_i$ denote the adjoint of multiplication by $L_i$
on the space of holomorphic polynomials, characterized by
$\langle L_iH,K\rangle=\langle H,\partial_iK\rangle$
for all holomorphic polynomials $H$ and $K$.
Since $\E|L_i|^2=1$, the unitary invariance of the
standard complex Gaussian measure allows us to choose
coordinates in which $L_i(z)=z_1$.
When $L_i(z)=z_1$, we have $\partial_i=\partial/\partial z_1$
by the orthogonality of monomials with respect to the Gaussian
inner product and the identity $\norm{z_1^k}^2=k!$.
The product rule therefore gives
$\partial_i(L_iH)=H+L_i\partial_iH$ for every
holomorphic polynomial $H$. By the definition of
$\partial_i$, we have
\begin{equation}\label{eq:multiplication-norm}
    \norm{L_iH}^2
    =\langle H,\partial_i(L_iH)\rangle
    =\norm H^2+\norm{\partial_iH}^2.
\end{equation}

By \eqref{eq:permutation-law}, the probability that
$\sigma$ fixes $i$ is
$p_{ii}=\per C[-\{i\}]/\per C$. Hence
$\per C[-\{i\}]=(1-m_i)\per C$.
Applying \eqref{eq:wick-formula}, we obtain
\begin{equation}\label{eq:minor-norms}
    \begin{aligned}
        \norm{L_iL_jF}^2&=\per C,\\
        \norm{L_jF}^2&=(1-m_i)\per C,\\
        \norm{L_iF}^2&=(1-m_j)\per C,\\
        \norm F^2&=\delta\per C.
    \end{aligned}
\end{equation}
Taking $H=L_jF$ in \eqref{eq:multiplication-norm}
and using \eqref{eq:minor-norms} gives
\begin{equation}\label{eq:derivative-norm}
    \norm{\partial_i(L_jF)}^2
    =\norm{L_iL_jF}^2-\norm{L_jF}^2
    =m_i\per C.
\end{equation}
On the other hand, by the definition of $\partial_i$
and \eqref{eq:wick-formula},
\[
    \langle\partial_i(L_jF),F\rangle
    =\langle L_jF,L_iF\rangle
    =\per C(i\mid j).
\]
Since $p_{ij}\per C=c_{ij}\per C(i\mid j)$ by
\eqref{eq:permutation-law}, the Cauchy--Schwarz
inequality, together with \eqref{eq:minor-norms}
and \eqref{eq:derivative-norm}, yields
\begin{equation}\label{eq:minor-cs}
    p_{ij}^2
    \leq\frac{c_{ij}^2}{(\per C)^2}
    \norm{\partial_i(L_jF)}^2\norm F^2
    =c_{ij}^2m_i\delta.
\end{equation}
Interchanging $i$ and $j$ in \eqref{eq:minor-cs}
and using $p_{ij}=p_{ji}$, we also obtain
$p_{ij}^2\leq c_{ij}^2m_j\delta$.

Taking $H=F$ in \eqref{eq:multiplication-norm}
gives $\norm F^2\leq\norm{L_iF}^2$. The same
argument with $j$ in place of $i$ gives
$\norm F^2\leq\norm{L_jF}^2$. Therefore,
by \eqref{eq:minor-norms},
\begin{equation}\label{eq:delta-diagonal}
    \delta\leq\min\{1-m_i,1-m_j\}.
\end{equation}
Combining \eqref{eq:minor-cs} with
\eqref{eq:delta-diagonal}, we obtain
$p_{ij}^2\leq c_{ij}^2m_i(1-m_j)$.
Interchanging $i$ and $j$ yields
$p_{ij}^2\leq c_{ij}^2m_j(1-m_i)$, which proves
\eqref{eq:minor}.

If $c_{ij}>0$, then $c_{ij}^2m_i>0$ by \eqref{eq:m-properties}.
Hence \eqref{eq:delta} and \eqref{eq:minor-cs} give
\[
    p_{ij}^2<\frac{c_{ij}^2m_i}{(1+c_{ij})^2},
\]
and \eqref{eq:basiccap} follows by taking square roots.

To prove \eqref{eq:exit}, we consider the probability
that $\sigma$ leaves the set $\{i,j\}$ invariant.
Since $\sigma$ is a permutation,
$\sigma(\{i,j\})\ne\{i,j\}$ if and only if at least
one of $\sigma(i)$ and $\sigma(j)$ lies outside
$\{i,j\}$. By the union bound and the symmetry of $P$,
\begin{align}
    \Prob(\sigma(\{i,j\})\ne\{i,j\})
    &\leq\Prob(\sigma(i)\notin\{i,j\})
       +\Prob(\sigma(j)\notin\{i,j\})\notag\\
    &=m_i+m_j-2p_{ij}.
    \label{eq:union-bound}
\end{align}
If $\sigma(\{i,j\})=\{i,j\}$, the restriction of
$\sigma$ to $\{i,j\}$ is either the identity or
the transposition $(i\,j)$. Summing the probabilities
of such permutations in \eqref{eq:permutation-law}
gives
\[
    \Prob(\sigma(\{i,j\})=\{i,j\})
    =\frac{(1+c_{ij}^2)\per C[-\{i,j\}]}{\per C}
    =(1+c_{ij}^2)\delta.
\]
It follows from \eqref{eq:delta} and
\eqref{eq:union-bound} that
\[
    m_i+m_j-2p_{ij}
    \geq1-(1+c_{ij}^2)\delta
    >\frac{2c_{ij}}{(1+c_{ij})^2}.
\]
This proves \eqref{eq:exit}.
\end{proof}

\begin{proof}[Proof of Lemma~\ref{lem:marginals}]
Recall that $r=x^2/(1+x)$ and $u(r)=x/(1+r)$,
where $x=x(r)$ is the unique positive solution of
$r=x^2/(1+x)$. Since $x(r)$ is strictly increasing and
$u(r)=1-1/(1+x+x^2)$, the function $u$ is a strictly
increasing bijection from $(0,\infty)$ onto $(0,1)$.

\medskip
\noindent\emph{Step 1. Construction of the parameters
satisfying \eqref{eq:balance}.}

Extend $u$ to $[0,\infty)$ by setting $u(0)=0$.
Then $r\mapsto ru(r)$ is a continuous strictly
increasing bijection from $[0,\infty)$ onto itself.

Let $d_-=\min_{i\in[n]}\sum_{j\ne i}c_{ij}$ and
$d_+=\max_{i\in[n]}\sum_{j\ne i}c_{ij}$.
By the minimality of $n$, every row of $C$ contains
a positive off-diagonal entry, so $d_->0$.

For each $i\in[n]$, set $r_i^{(0)}=d_-$ and define
$r_i^{(k+1)}$ recursively as the unique nonnegative
solution of
\begin{equation}\label{eq:parameter-iteration}
    r_i^{(k+1)}u(r_i^{(k+1)})
    =\sum_{j\ne i}c_{ij}u(r_j^{(k)}),
    \qquad k\geq0.
\end{equation}
Since
\[
    r_i^{(1)}u(r_i^{(1)})
    =u(d_-)\sum_{j\ne i}c_{ij}
    \geq d_-u(d_-),
\]
the monotonicity of $r\mapsto ru(r)$ implies that
$r_i^{(1)}\geq d_-=r_i^{(0)}$.
By induction, using the monotonicity of both $u$
and $r\mapsto ru(r)$ in
\eqref{eq:parameter-iteration}, we obtain
$r_i^{(k+1)}\geq r_i^{(k)}$ for every $i\in[n]$
and $k\geq0$.

We next show that $r_i^{(k)}\leq d_+$ for every
$i\in[n]$ and $k\geq0$.
The assertion holds for $k=0$. If
$r_j^{(k)}\leq d_+$ for every $j\in[n]$, then
\eqref{eq:parameter-iteration} gives
\[
    r_i^{(k+1)}u(r_i^{(k+1)})
    \leq u(d_+)\sum_{j\ne i}c_{ij}
    \leq d_+u(d_+).
\]
Thus $r_i^{(k+1)}\leq d_+$ by the monotonicity
of $r\mapsto ru(r)$, completing the induction.

For every $i\in[n]$, the sequence
$(r_i^{(k)})_{k\geq0}$ is nondecreasing and bounded
above by $d_+$. It therefore converges to a limit
$r_i\in[d_-,d_+]$. In particular, $r_i>0$.
Passing to the limit in \eqref{eq:parameter-iteration}
and using the continuity of $u$, we obtain
$r_i u_i=\sum_{j\ne i}c_{ij}u_j$ with $u_i=u(r_i)$.
This establishes \eqref{eq:balance}.

\medskip
\noindent\emph{Step 2. Proof of \eqref{eq:marginal}.}

Suppose that \eqref{eq:marginal} fails. Choose
$i\in[n]$ maximizing $\sqrt{m_i(1+r_i^2)}/r_i$
among all indices satisfying $r_i\leq2$.
Since \eqref{eq:marginal} fails for at least one such
index, the choice of $i$ gives
\begin{equation}\label{eq:marginal-violation}
    m_i>\frac{r_i^2}{1+r_i^2}.
\end{equation}
We distinguish two cases according to whether
$r_j\leq r_i$ or $r_j>r_i$.

If $r_j\leq r_i$, then $r_j\leq2$.
By the choice of $i$ and the monotonicity of
$r/(u(r)\sqrt{1+r^2})$ on $(0,2]$
established in Lemma~\ref{lem:weight} in Appendix~\ref{sec:aux}, we have
\[
    \sqrt{\frac{m_j}{m_i}}
    \leq\frac{r_j\sqrt{1+r_i^2}}
    {r_i\sqrt{1+r_j^2}}
    \leq\frac{u_j}{u_i}.
\]
Consequently, \eqref{eq:minor} gives
\[
    p_{ij}\leq c_{ij}\sqrt{(1-m_i)m_j}
    \leq c_{ij}\sqrt{m_i(1-m_i)}\,\frac{u_j}{u_i}.
\]

If $r_j>r_i$, then $u_j>u_i$ by the strict
monotonicity of $u$. Moreover,
\[
    \min\{m_i(1-m_j),m_j(1-m_i)\}
    =\min\{m_i,m_j\}-m_im_j
    \leq m_i(1-m_i).
\]
Indeed, if $m_j\geq m_i$, the minimum equals
$m_i(1-m_j)\leq m_i(1-m_i)$; if $m_j<m_i$,
it equals $m_j(1-m_i)<m_i(1-m_i)$.
It follows from \eqref{eq:minor} that
\[
    p_{ij}\leq c_{ij}\sqrt{m_i(1-m_i)}
    \leq c_{ij}\sqrt{m_i(1-m_i)}\,\frac{u_j}{u_i}.
\]

Hence, for every $j\ne i$,
\begin{equation}\label{eq:weighted-marginal}
    p_{ij}\leq c_{ij}\sqrt{m_i(1-m_i)}\,\frac{u_j}{u_i}.
\end{equation}
Summing \eqref{eq:weighted-marginal} over $j\ne i$
and using \eqref{eq:balance}, we obtain
\[
    m_i=\sum_{j\ne i}p_{ij}
    \leq\frac{\sqrt{m_i(1-m_i)}}{u_i}
    \sum_{j\ne i}c_{ij}u_j
    =r_i\sqrt{m_i(1-m_i)}.
\]
Since $m_i>0$ by \eqref{eq:m-properties}, squaring
both sides and dividing by $m_i$ yields
$m_i\leq r_i^2/(1+r_i^2)$, which contradicts
\eqref{eq:marginal-violation}.
Thus \eqref{eq:marginal} holds.

\medskip
\noindent\emph{Step 3. Proof of \eqref{eq:cap}.}

Fix distinct $i,j\in[n]$. If $c_{ij}=0$, then
$p_{ij}=0$ by \eqref{eq:permutation-law}, and
\eqref{eq:cap} holds since $m_i,r_i>0$.
Assume henceforth that $c_{ij}>0$.
For simplicity, write $r=r_i$, $m=m_i$ and
$w=p_{ij}/\sqrt m$. Since $c_{ij}\leq1$,
inequality \eqref{eq:basiccap} gives
\begin{equation}\label{eq:w-upper}
    w<\frac{c_{ij}}{1+c_{ij}}\leq\frac12.
\end{equation}

By \eqref{eq:w-upper}, it remains to prove that
$w<r/(r+\lambda)$.
Suppose, to the contrary, that
\begin{equation}\label{eq:w-contradiction}
    w\geq\frac{r}{r+\lambda}.
\end{equation}
Combining \eqref{eq:w-upper} and
\eqref{eq:w-contradiction}, we obtain
\[
    \frac{r}{r+\lambda}
    \leq w<\frac{c_{ij}}{1+c_{ij}}\leq\frac12.
\]
It follows that $r<\lambda$ and $c_{ij}>r/\lambda$.
Since $\lambda=21/20<2$, we may apply
\eqref{eq:marginal} to obtain
$m\leq r^2/(1+r^2)$. Therefore,
by \eqref{eq:w-contradiction} and the
Cauchy--Schwarz inequality,
\[
    \frac{w}{\sqrt m}
    \geq\frac{\sqrt{1+r^2}}{r+\lambda}
    \geq\frac1{\sqrt{1+\lambda^2}}
    =\frac{20}{29}>\frac23.
\]
On the other hand, $p_{ij}\leq m$ implies that
$w\leq\sqrt m$. Hence
\begin{equation}\label{eq:w-difference}
    0\leq\sqrt m-w<\frac w2.
\end{equation}

Since $t\mapsto t(1-t)$ is strictly increasing
on $[0,1/2]$, inequality \eqref{eq:w-upper} gives
$c_{ij}/(1+c_{ij})^2>w(1-w)$.
Substituting $p_{ij}=w\sqrt m$ into
\eqref{eq:exit} and using \eqref{eq:w-difference},
we obtain
\begin{equation}\label{eq:offdiag-lower}
    \begin{aligned}
        m_j
        &>2w(1-w)+2w\sqrt m-m\\
        &=2w-w^2-(\sqrt m-w)^2\\
        &>2w-\frac54w^2>\frac43w,
    \end{aligned}
\end{equation}
where the last inequality follows from
$w<1/2$ in \eqref{eq:w-upper}.

We next derive an upper bound for $m_j$.
Since all terms in the sum in \eqref{eq:balance}
are nonnegative, we have
$c_{ij}u_j\leq r_i u_i=ru_i$.
Together with $c_{ij}>r/\lambda$, this gives
\[
    u_j\leq\frac{r}{c_{ij}}u_i
    <\lambda u(r)<u(4r/3),
\]
where the last inequality follows from
Lemma~\ref{lem:weight} in Appendix~\ref{sec:aux}, since $0<r<\lambda$.
By the strict monotonicity of $u$, we obtain
$r_j<4r/3<2$.

Applying \eqref{eq:marginal} to $m_j$ and using
the second inequality in \eqref{eq:weight-inequalities},
together with \eqref{eq:w-contradiction}, we obtain
\[
    m_j\leq\frac{r_j^2}{1+r_j^2}
    <\frac{16r^2}{9+16r^2}
    <\frac43\frac{r}{r+\lambda}
    \leq\frac43w.
\]
This contradicts \eqref{eq:offdiag-lower}.
Consequently, $w<r/(r+\lambda)$, which, together
with \eqref{eq:w-upper}, proves \eqref{eq:cap}.
\end{proof}

\section{A Gaussian lower bound}\label{sec:gaussian}

To prove Lemma~\ref{lem:gaussian}, we use the Gaussian
representation of $\per A$ in \eqref{eq:wick-formula}.
The following lemma allows us to replace the factors
in the Gaussian moment by suitable radial functions
before changing the covariance matrix.

\begin{lem}\label{lem:radial}
Let $L_1,\ldots,L_n$ be complex linear functions on $\C^d$,
equipped with the standard complex Gaussian measure, such that
$\E|L_i|^2=1$ for every $i\in[n]$.
For each $i\in[n]$, let $f_i:[0,\infty)\to(0,\infty)$
be a continuous function of at most polynomial growth
satisfying $\int_0^\infty f_i(t)e^{-t}\,dt=1$.
Suppose that $f_i(t)/t$ is nonincreasing on $(0,\infty)$
and that $\log f_i(|z|^2)$ is subharmonic on $\C$
for every $i\in[n]$. Then
\begin{equation}\label{eq:radial-bound}
    \E\prod_{i=1}^n|L_i|^2
    \geq\E\prod_{i=1}^n f_i(|L_i|^2).
\end{equation}
\end{lem}

\begin{proof}
Fix $i\in[n]$ and let $W$ be a nonnegative subharmonic
function of at most polynomial growth on $\C$.
The circular mean
$M(t)=\frac{1}{2\pi}\int_0^{2\pi}
W(\sqrt t e^{\mathrm{i}\theta})\,d\theta$
is nondecreasing in $t$ by subharmonicity.

Since $\int_0^\infty f_i(t)e^{-t}\,dt=1$, we have
$\int_0^\infty(t-f_i(t))e^{-t}\,dt=0$.
Moreover, $f_i(0)>0$ and $f_i(t)/t$ is nonincreasing
on $(0,\infty)$. Hence there exists $t_0>0$ such that
$t-f_i(t)\leq0$ for $0\leq t\leq t_0$ and
$t-f_i(t)\geq0$ for $t\geq t_0$.
By the monotonicity of $M$, we obtain
\begin{equation}\label{eq:radial-integral}
    \int_0^\infty(t-f_i(t))M(t)e^{-t}\,dt
    =\int_0^\infty(t-f_i(t))(M(t)-M(t_0))e^{-t}\,dt\geq0.
\end{equation}
Writing the integrals in polar coordinates, we see that
\eqref{eq:radial-integral} is equivalent to
\begin{equation}\label{eq:radial-one-variable}
    \int_\C |z|^2W(z)e^{-|z|^2}\,dA(z)
    \geq
    \int_\C f_i(|z|^2)W(z)e^{-|z|^2}\,dA(z),
\end{equation}
where $dA$ denotes planar Lebesgue measure.

We apply \eqref{eq:radial-one-variable} successively
to replace $|L_i|^2$ by $f_i(|L_i|^2)$ for $i=1,\ldots,n$.
Since $\E|L_i|^2=1$, the unitary invariance of the standard
complex Gaussian measure allows us to choose coordinates
in which $L_i(z)=z_1$.
For fixed $z_2,\ldots,z_d$, each $L_j$ with $j\ne i$
is an affine holomorphic function of $z_1$.

Set
\[
    W=\prod_{j=1}^{i-1}f_j(|L_j|^2)
      \prod_{j=i+1}^n|L_j|^2.
\]
If $L_j$ vanishes identically as a function of $z_1$
for some $j>i$, then $W$ vanishes identically and
\eqref{eq:radial-one-variable} holds with equality.
Otherwise,
\[
    \log W
    =\sum_{j=1}^{i-1}\log f_j(|L_j|^2)
     +\sum_{j=i+1}^n\log|L_j|^2
\]
is subharmonic as a function of $z_1$.
Indeed, $\log|L_j|^2$ is subharmonic, and
$\log f_j(|L_j|^2)$ is subharmonic because the
composition of a subharmonic function with a holomorphic
function is subharmonic.
Since the exponential function is convex and increasing,
$W$ is also subharmonic.

The polynomial growth of the functions $f_j$ ensures
that $W$ and the integrands in \eqref{eq:radial-one-variable}
are integrable with respect to the Gaussian measure.
Applying \eqref{eq:radial-one-variable} to the variable
$z_1=L_i(z)$ and then integrating over $z_2,\ldots,z_d$,
we obtain
\[
    \E\left[
    \prod_{j=1}^{i-1}f_j(|L_j|^2)
    \prod_{j=i}^n|L_j|^2
    \right]
    \geq
    \E\left[
    \prod_{j=1}^i f_j(|L_j|^2)
    \prod_{j=i+1}^n|L_j|^2
    \right].
\]
Applying the inequality for $i=1,\ldots,n$ proves
\eqref{eq:radial-bound}.
\end{proof}

For $x>0$, define
\begin{equation}\label{eq:radial-function}
    f_x(t)=
    \begin{cases}
    \dfrac{1}{1+x}
    \exp\left(\dfrac{xt}{1+x}\right),
    &0\leq t\leq1/x,\\[2mm]
    \dfrac{x}{1+x}e^{1/(1+x)}t,
    &t\geq1/x.
    \end{cases}
\end{equation}
Put
$\Phi(x)=\frac1{1+x}\int_0^\infty
\log f_x(t)e^{-t/(1+x)}\,dt$.
Lemma~\ref{lem:gaussian-identity} in Appendix~\ref{sec:aux} verifies that $f_x$
satisfies the hypotheses of Lemma~\ref{lem:radial}
and establishes the identity
$g(r)=2(\Phi(x)-D(x)/(1+r))$ for $x=x(r)$;
see \eqref{eq:phi-g}.

\begin{proof}[Proof of Lemma~\ref{lem:gaussian}]
Since $A\in\mathbb C_n$, there exist unit vectors
$v_1,\ldots,v_n\in\C^n$ such that $a_{ij}=v_i^*v_j$
for all $i,j\in[n]$.
Let $L_i(z)=v_i^*z$, where $z$ is a standard complex
Gaussian vector in $\C^n$.
Then $\E[L_i\overline{L_j}]=a_{ij}$ and
$\E|L_i|^2=1$ for every $i\in[n]$.

Set $T=\sum_{i=1}^n u_i v_iv_i^*$ and $x_i=x(r_i)$.
Since $c_{ij}=|v_i^*v_j|^2$ and $c_{ii}=1$,
the balance equation \eqref{eq:balance} gives
\begin{equation}\label{eq:covariance-parameters}
    v_i^*Tv_i
    =\sum_{j=1}^n c_{ij}u_j
    =(1+r_i)u_i=x_i.
\end{equation}
Applying \eqref{eq:wick-formula} and
\eqref{eq:radial-bound} with the functions
$f_{x_i}$ defined in \eqref{eq:radial-function},
we obtain
\begin{equation}\label{eq:modified-gaussian}
    \per A=\E\prod_{i=1}^n|L_i|^2
    \geq\E\prod_{i=1}^n f_{x_i}(|L_i|^2).
\end{equation}

Let $\mu$ be the standard complex Gaussian measure on $\C^n$
and $\nu$ the centered circular complex Gaussian measure with
covariance matrix $I+T$.
Since $T\in\mathbb P_n$, the matrix $I+T$ is positive
definite, and $\mu$ and $\nu$ are mutually absolutely
continuous. The Radon--Nikodym derivative is
\[
    \frac{d\nu}{d\mu}(z)
    =\frac{1}{\det(I+T)}
    \exp\bigl(z^*(I-(I+T)^{-1})z\bigr).
\]
Using $\int_{\C^n}zz^*\,d\nu(z)=I+T$, we compute
the relative entropy of $\nu$ with respect to $\mu$:
\begin{equation}\label{eq:gaussian-relative-entropy}
    \begin{aligned}
    \int_{\C^n}\log\frac{d\nu}{d\mu}\,d\nu
    &=-\log\det(I+T)
    +\tr\bigl((I-(I+T)^{-1})(I+T)\bigr)\\
    &=\tr T-\log\det(I+T).
    \end{aligned}
\end{equation}

Under $\nu$, the variable $L_i$ is a centered complex
Gaussian variable of variance
$v_i^*(I+T)v_i=1+x_i$ by \eqref{eq:covariance-parameters}.
Thus $|L_i|^2$ has density
$(1+x_i)^{-1}e^{-t/(1+x_i)}$ on $[0,\infty)$.
By the definition of $\Phi$,
\[
    \int_{\C^n}\log f_{x_i}(|L_i|^2)\,d\nu
    =\Phi(x_i).
\]
The function $\log f_{x_i}$ is bounded below and
has at most logarithmic growth at infinity, so
the integral is finite.

Changing the measure in \eqref{eq:modified-gaussian}
from $\mu$ to $\nu$ and applying Jensen's inequality
for the logarithm, we obtain
\begin{align}
    \log\per A
    &\geq
    \log\int_{\C^n}
    \left(\prod_{i=1}^n f_{x_i}(|L_i|^2)\right)
    \frac{d\mu}{d\nu}\,d\nu \notag\\
    &\geq
    \sum_{i=1}^n\int_{\C^n}
    \log f_{x_i}(|L_i|^2)\,d\nu
    -\int_{\C^n}\log\frac{d\nu}{d\mu}\,d\nu \notag\\
    &=\log\det(I+T)-\tr T+\sum_{i=1}^n\Phi(x_i),
    \label{eq:gaussian-jensen}
\end{align}
where the last equality follows from
\eqref{eq:gaussian-relative-entropy}.

We next estimate $\log\det(I+T)$ in
\eqref{eq:gaussian-jensen}.
For $0\leq s\leq1$, the Cauchy--Schwarz inequality
and $v_i^*v_i=1$ give
\[
    v_i^*(I+sT)^{-1}v_i
    \geq\frac{1}{v_i^*(I+sT)v_i}
    =\frac{1}{1+sx_i}.
\]
Since $T=\sum_{i=1}^n u_i v_iv_i^*$,
differentiating $\log\det(I+sT)$ with respect to $s$
and integrating over $[0,1]$ yield
\begin{align}
    \log\det(I+T)
    &=\int_0^1\tr\bigl(T(I+sT)^{-1}\bigr)\,ds
    \notag\\
    &=\sum_{i=1}^n u_i\int_0^1
    v_i^*(I+sT)^{-1}v_i\,ds
    \notag\\
    &\geq\sum_{i=1}^n u_i\int_0^1
    \frac{ds}{1+sx_i}
    =\sum_{i=1}^n\frac{\log(1+x_i)}{1+r_i},
    \label{eq:logdet-lower}
\end{align}
where the last equality follows from
\eqref{eq:covariance-parameters}.

Moreover, since $v_i^*v_i=1$ and
$x_i=(1+r_i)u_i$, we have
$\tr T=\sum_{i=1}^n u_i
=\sum_{i=1}^n x_i/(1+r_i)$.
Substituting \eqref{eq:logdet-lower} into
\eqref{eq:gaussian-jensen} and recalling that
$D(x)=x-\log(1+x)$, we obtain
\[
    2\log\per A
    \geq2\sum_{i=1}^n
    \left(\Phi(x_i)-\frac{D(x_i)}{1+r_i}\right)
    =\sum_{i=1}^n g(r_i),
\]
where the last equality follows from \eqref{eq:phi-g}.
This proves \eqref{eq:gaussian-lower}.
\end{proof}

\section{An entropy upper bound}\label{sec:entropy}

To prove Lemma~\ref{lem:upper}, we use an entropy inequality
for the permanent due to Anari and Rezaei \cite{AR25}.

For a probability vector $y=(y_1,\ldots,y_k)$, let
$\xi_1,\ldots,\xi_k$ be independent random variables uniformly
distributed on $[0,1]$. With the convention $0\log0=0$, define
\begin{equation}\label{eq:entropy-T}
    \mathcal T(y)=\int_0^1\frac{\E[S_t\log S_t]}{t}\,dt,
    \qquad S_t=\sum_{j:\xi_j\leq t}y_j.
\end{equation}
For $0<t\leq1$, expanding $S_t$ in $\E[S_t\log S_t]$
and conditioning on $\xi_j\leq t$ give
\[
    \frac{\E[S_t\log S_t]}{t}
    =\sum_{j:y_j>0}y_j
    \E\log\left(y_j+
    \sum_{\ell\ne j:\xi_\ell\leq t}y_\ell\right).
\]
Integrating over $t\in[0,1]$ and using the uniform distribution
of $\xi_j$, we obtain
\begin{equation}\label{eq:entropy-order}
    \mathcal T(y)=
    \sum_{j:y_j>0}y_j
    \E\log\left(\sum_{\ell:\xi_\ell\leq\xi_j}y_\ell\right).
\end{equation}
In particular, $\mathcal T(y)$ is finite, since
$y_j\leq\sum_{\ell:\xi_\ell\leq\xi_j}y_\ell\leq1$
whenever $y_j>0$.

The entropy bound of Anari and Rezaei \cite{AR25},
expressed in terms of \eqref{eq:entropy-order}, gives
the following lemma.

\begin{lem}\label{lem:ar}
Let $C=(c_{ij})\in\mathbb M_n$ be nonnegative with $\per C>0$,
and let $P=(p_{ij})$ be the matrix of marginal probabilities
associated with \eqref{eq:permutation-law}.
Denote by $P_i$ the $i$th row of $P$. Then
\begin{equation}\label{eq:ar-bound}
    \log\per C
    \leq\sum_{\substack{i,j\in[n]\\p_{ij}>0}}p_{ij}\log\frac{c_{ij}}{p_{ij}}
    +\sum_{i=1}^n\mathcal T(P_i).
\end{equation}
\end{lem}

Let $h(m)=-m\log m-(1-m)\log(1-m)$ be the binary entropy
function on $[0,1]$. For $0\leq m\leq1$ and
$1/2\leq\theta\leq1$, define
\begin{equation}\label{eq:entropy-b}
    b(m,\theta)
    =h(m)+\mathcal T(1-m,m\theta,m(1-\theta)).
\end{equation}
We shall use the marginal bounds \eqref{eq:marginal} and
\eqref{eq:cap} to reduce \eqref{eq:ar-bound} to the scalar
inequality in Lemma~\ref{lem:scalarcomparison} in Appendix~\ref{sec:scalarentropy}.

\begin{proof}[Proof of Lemma~\ref{lem:upper}]
Let $r_1,\ldots,r_n$ be positive numbers satisfying
\eqref{eq:balance}--\eqref{eq:cap}, and define
\begin{equation}\label{eq:theta}
    \theta_i=\min\left(1,\frac1{2\sqrt{m_i}},
    \frac{r_i}{(r_i+\lambda)\sqrt{m_i}}\right)
    \qquad(i\in[n]).
\end{equation}
Since $p_{ij}\leq m_i$ for $j\ne i$, it follows from
\eqref{eq:cap} that $p_{ij}\leq m_i\theta_i$
for every $j\ne i$.

We claim that $1/2\leq\theta_i\leq1$.
If $r_i\geq\lambda$, then $r_i/(r_i+\lambda)\geq1/2$.
Since $0<m_i<1$, the assertion follows directly from
\eqref{eq:theta}.
If $r_i<\lambda$, then $r_i<2$, so \eqref{eq:marginal}
and the Cauchy--Schwarz inequality give
\[
    \frac{r_i}{(r_i+\lambda)\sqrt{m_i}}
    \geq\frac{\sqrt{1+r_i^2}}{r_i+\lambda}
    \geq\frac1{\sqrt{1+\lambda^2}}
    =\frac{20}{29}>\frac12.
\]
Hence $1/2\leq\theta_i\leq1$ for every $i\in[n]$.

Since $\sum_{j\ne i}p_{ij}=m_i$, Jensen's inequality
for the logarithm and \eqref{eq:balance} yield
\begin{equation}\label{eq:entropy-jensen}
    \sum_{j\ne i:p_{ij}>0}\frac{p_{ij}}{m_i}
    \log\frac{c_{ij}u_j}{p_{ij}u_i}
    \leq\log\frac{\sum_{j\ne i}c_{ij}u_j}{m_i u_i}
    =\log\frac{r_i}{m_i}.
\end{equation}
Multiplying \eqref{eq:entropy-jensen} by $m_i$ and summing
over $i\in[n]$, we obtain
\[
    \sum_{i\ne j:p_{ij}>0}p_{ij}\log\frac{c_{ij}}{p_{ij}}
    \leq\sum_{i=1}^n m_i\log\frac{r_i}{m_i},
\]
because the symmetry of $P$ implies that
$\sum_{i\ne j}p_{ij}(\log u_j-\log u_i)=0$.
Moreover, since $c_{ii}=1$ and $p_{ii}=1-m_i$, the
diagonal contribution to the first sum in \eqref{eq:ar-bound}
is $-\sum_{i=1}^n(1-m_i)\log(1-m_i)$.
Consequently, \eqref{eq:ar-bound} gives
\begin{equation}\label{eq:entropy-row}
    \log\per C
    \leq\sum_{i=1}^n
    \bigl(m_i\log r_i+h(m_i)+\mathcal T(P_i)\bigr).
\end{equation}

By \eqref{eq:entropy-T}, the function $\mathcal T$ is convex
on the probability simplex, since $S_t$ is linear in $y$
and $s\mapsto s\log s$ is convex on $[0,\infty)$.
Moreover, $\mathcal T$ is symmetric because
$\xi_1,\ldots,\xi_k$ are independent and identically
distributed. Thus $\mathcal T$ is Schur-convex.
Adding zero coordinates to a probability vector does not
change the value of $\mathcal T$.

Fix $i\in[n]$. Since $p_{ij}\leq m_i\theta_i$ for $j\ne i$,
$\sum_{j\ne i}p_{ij}=m_i$, and $\theta_i\geq1/2$,
the vector $(p_{ij})_{j\ne i}$ is majorized by
$(m_i\theta_i,m_i(1-\theta_i),0,\ldots,0)$,
after appending zero coordinates if necessary.
Indeed, its largest entry is at most $m_i\theta_i$,
while the sum of any two or more entries is at most $m_i$.
Appending the same coordinate to two vectors preserves
the majorization relation. Since $p_{ii}=1-m_i$,
the Schur-convexity of $\mathcal T$ gives
\[
    \mathcal T(P_i)
    \leq\mathcal T(1-m_i,m_i\theta_i,m_i(1-\theta_i)).
\]
Substituting this inequality into \eqref{eq:entropy-row}
and using the definition of $b$ in \eqref{eq:entropy-b},
we obtain
\begin{equation}\label{eq:entropy-reduced}
    \log\per C
    \leq\sum_{i=1}^n
    \bigl(m_i\log r_i+b(m_i,\theta_i)\bigr).
\end{equation}

By \eqref{eq:marginal} and \eqref{eq:theta}, the pair
$(r_i,m_i)$ satisfies the hypotheses of
Lemma~\ref{lem:scalarcomparison} in Appendix~\ref{sec:scalarentropy}
for every $i\in[n]$. Applying \eqref{eq:scalar-comparison} to
each summand in \eqref{eq:entropy-reduced}, we obtain
\[
    \log\per C
    \leq\sum_{i=1}^n\bigl(m_i\log r_i+b(m_i,\theta_i)\bigr)
    <\sum_{i=1}^n g(r_i),
\]
which proves \eqref{eq:entropy-upper}.
\end{proof}

\appendix
\section{Auxiliary scalar estimates}\label{sec:aux}

\begin{lem}\label{lem:weight}
The function $r/(u(r)\sqrt{1+r^2})$ is strictly increasing
on $(0,2]$. Moreover,
\begin{equation}\label{eq:weight-inequalities}
    u(4r/3)>\lambda u(r),\qquad
    \frac{16r^2}{9+16r^2}<\frac43\frac{r}{r+\lambda}
    \qquad(0<r<\lambda).
\end{equation}
\end{lem}

\begin{proof}
Recall that $r=x^2/(1+x)$ and $u(r)=x/(1+r)$, where $x=x(r)$.
Differentiation gives
$(1+r)ru'(r)/u(r)=(2x+1)/((x+1)(x+2))$.
Since
\[
    \frac47-\frac{2x+1}{(x+1)(x+2)}
    =\frac{4x^2-2x+1}{7(x+1)(x+2)}>0,
    \qquad
    \frac{2x+1}{(x+1)(x+2)}-\frac25
    =\frac{3-2(x-1)^2}{5(x+1)(x+2)}>0
    \quad(0<x<11/5),
\]
and $r\leq7/5$ implies $x<11/5$, we have
\begin{equation}\label{eq:uder}
    \frac{ru'(r)}{u(r)}<\frac4{7(1+r)}\quad(r>0),\qquad
    \frac{ru'(r)}{u(r)}>\frac2{5(1+r)}\quad(0<r\leq7/5).
\end{equation}
For $0<r\leq2$, the first inequality in \eqref{eq:uder} gives
\[
    r\frac{d}{dr}\log\frac{r}{u(r)\sqrt{1+r^2}}
    =\frac1{1+r^2}-\frac{ru'(r)}{u(r)}
    >\frac{3+7r-4r^2}{7(1+r)(1+r^2)}>0,
\]
where $3+7r-4r^2\geq1$ on $[0,2]$ by concavity.
This proves the asserted monotonicity.

If $0<r<\lambda=21/20$, then $4r/3<7/5$. Integrating the
second inequality in \eqref{eq:uder} over $[r,4r/3]$, we obtain
\[
    \log\frac{u(4r/3)}{u(r)}
    >\frac25\log\frac{4r+4}{4r+3}
    \geq\frac25\log\frac{41}{36}>\log\lambda,
\]
where the last inequality follows from $(41/36)^2>(21/20)^5$.
The second inequality in \eqref{eq:weight-inequalities} is equivalent
to $4r^2-12\lambda r+9>0$, which holds because
$4r^2-12\lambda r+9\geq9-8\lambda^2=9/50$ on $[0,\lambda]$.
\end{proof}

\begin{lem}\label{lem:gaussian-identity}
For $x>0$, the function $f_x$ defined in \eqref{eq:radial-function}
satisfies the hypotheses of Lemma~\ref{lem:radial}.
Moreover, writing $\beta=1/[x(1+x)]$, we have
\begin{equation}\label{eq:phi}
    \Phi(x)=-\log(1+x)+x(1-e^{-\beta})
    +\int_\beta^\infty\frac{e^{-t}}{t}\,dt.
\end{equation}
For $r=x^2/(1+x)$, one has
\begin{equation}\label{eq:phi-g}
    g(r)=2\left(\Phi(x)-\frac{D(x)}{1+r}\right).
\end{equation}
\end{lem}

\begin{proof}
By \eqref{eq:radial-function}, $f_x$ is positive, continuous
and of at most linear growth. Splitting the integral at $t=1/x$
gives $\int_0^\infty f_x(t)e^{-t}\,dt=1-e^{-\beta}+e^{-\beta}=1$.
For $0<t<1/x$, we have
$(\log(f_x(t)/t))'=x/(1+x)-1/t<0$, whereas $f_x(t)/t$
is constant for $t\geq1/x$. Thus $f_x(t)/t$ is nonincreasing.

To verify subharmonicity, note that $t(\log f_x)'(t)$
equals $xt/(1+x)$ for $0<t<1/x$ and one for $t>1/x$.
The function is nondecreasing, with an upward jump from
$1/(1+x)$ to one at $t=1/x$. Consequently,
$s\mapsto\log f_x(e^{2s})$ is convex on $\mathbb R$,
since its derivative is $2e^{2s}(\log f_x)'(e^{2s})$
wherever the derivative exists.
By the characterization of radial subharmonic functions,
$z\mapsto\log f_x(|z|^2)$ is subharmonic on
$\C\setminus\{0\}$. Since $\log f_x(|z|^2)$ is continuous
at the origin, the removable singularity theorem for
subharmonic functions gives subharmonicity on $\C$.
Thus $f_x$ satisfies the hypotheses of Lemma~\ref{lem:radial}.

Integrating by parts in the definition of $\Phi$ on the intervals
$[0,1/x]$ and $[1/x,\infty)$, and using the continuity of $f_x$
at $t=1/x$, we obtain
\[
    \Phi(x)=-\log(1+x)+\frac{x}{1+x}\int_0^{1/x}e^{-t/(1+x)}\,dt
    +\int_{1/x}^{\infty}\frac{e^{-t/(1+x)}}{t}\,dt.
\]
A change of variable in the last integral yields \eqref{eq:phi}.
Differentiating \eqref{eq:phi}, with
$\beta'=-(1+2x)/(x^2(1+x)^2)$, gives
\[
    \Phi'(x)=\frac{x}{1+x}-\frac{x^2}{(1+x)^2}e^{-1/[x(1+x)]}.
\]
As $x\downarrow0$, we have $\Phi(x)\to0$ by \eqref{eq:phi}, since
$\int_\beta^\infty e^{-t}\,dt/t\leq e^{-\beta}/\beta$.
Using $D'(x)=x/(1+x)$ and $D(0)=0$, we integrate the formula
for $\Phi'(x)$ to obtain
\[
    \Phi(x)=D(x)-\int_0^x\frac{t^2}{(1+t)^2}e^{-1/[t(1+t)]}\,dt.
\]
Substitution into \eqref{eq:gdef} proves \eqref{eq:phi-g}.
\end{proof}

\section{Scalar estimates for the entropy bound}\label{sec:scalarentropy}

The scalar inequality needed in the proof of
Lemma~\ref{lem:upper} is as follows.

\begin{lem}\label{lem:scalarcomparison}
Let $r>0$ and $0<m\leq1$, and assume that $m\leq r^2/(1+r^2)$
if $r\leq\lambda$. For
$\theta=\min(1,1/(2\sqrt m),r/((r+\lambda)\sqrt m))$, one has
\begin{equation}\label{eq:scalar-comparison}
    m\log r+b(m,\theta)<g(r).
\end{equation}
\end{lem}

For $r>0$, set $\alpha=r/(r+\lambda)$ and define
\begin{equation}\label{eq:UK}
    U(r)=\frac12h(\alpha^2)+\alpha^2\log r,\qquad
    K(r)=\frac{13}{140}+\frac12\log(1+9r^2/20).
\end{equation}
We compare both sides of \eqref{eq:scalar-comparison} with $U(r)$
when $r\leq\lambda$ and with $K(r)$ when $r\geq\lambda$.

\begin{lem}\label{lem:scalarentropy}
For $0<r\leq\lambda$ and $0\leq m\leq r^2/(1+r^2)$,
\begin{equation}\label{eq:entropy-small-r}
    b\left(m,\min\left(1,\frac{r}{(r+\lambda)\sqrt m}\right)\right)
    +m\log r\leq U(r).
\end{equation}
For $r\geq\lambda$ and $0\leq m\leq1$,
\begin{equation}\label{eq:entropy-large-r}
    b\left(m,\min\left(1,\frac1{2\sqrt m}\right)\right)
    +m\log r<K(r).
\end{equation}
When $m=0$, the second argument of $b$ in both inequalities is
understood to be one.
\end{lem}

\begin{lem}\label{lem:scalargaussian}
The function $g$ defined in \eqref{eq:gdef} satisfies
\begin{equation}\label{eq:gaussian-comparison}
    g(r)>U(r)\quad(0<r\leq\lambda),\qquad
    g(r)>K(r)\quad(r\geq\lambda).
\end{equation}
\end{lem}

\begin{proof}[Proof of Lemma~\ref{lem:scalarcomparison}]
If $r\leq\lambda$, then $\theta=\min(1,r/((r+\lambda)\sqrt m))$,
so \eqref{eq:entropy-small-r} and \eqref{eq:gaussian-comparison} give
$m\log r+b(m,\theta)\leq U(r)<g(r)$.
If $r>\lambda$, then $\theta=\min(1,1/(2\sqrt m))$, and
\eqref{eq:entropy-large-r} and \eqref{eq:gaussian-comparison} give
$m\log r+b(m,\theta)<K(r)<g(r)$.
\end{proof}

We prove Lemma~\ref{lem:scalarentropy} below and
Lemma~\ref{lem:scalargaussian} in Appendix~\ref{sec:scalargaussian}.
We use the elementary inequalities
\begin{equation}\label{eq:log-elementary}
    \frac{2(z-1)}{z+1}<\log z<\frac{z-z^{-1}}2\qquad(z>1),
\end{equation}
which follow by differentiation. All numerical comparisons of fixed
logarithmic expressions in this section and Appendix~\ref{sec:scalargaussian}
can be verified
from the geometric series: for $z>1$ and $w=(z-1)/(z+1)$,
\begin{equation}\label{eq:logseries}
    0<\log z-2\sum_{k=0}^N\frac{w^{2k+1}}{2k+1}
    \leq\frac{2w^{2N+3}}{(2N+3)(1-w^2)}\qquad(N\geq0).
\end{equation}
For $1<z\leq5$, the remainder in \eqref{eq:logseries} is less
than $3\times10^{-9}$ when $N=20$. This suffices for the fixed
logarithmic comparisons in Appendices~\ref{sec:scalarentropy}
and \ref{sec:scalargaussian}. In particular, $\log3<11/10$
and $\log5>8/5$.

\begin{lem}\label{lem:gap}
For $0\leq m\leq1$ and $1/2\leq\theta\leq1$,
\begin{equation}\label{eq:gap}
    \frac12h(m)-b(m,\theta)=\frac m3h(\theta)
    +\frac16\int_0^{m\theta}\int_0^{m(1-\theta)}
    \frac{ds\,dt}{1-m+s+t}.
\end{equation}
In particular, $b(m,1)=h(m)/2$ and
\begin{equation}\label{eq:gap-lower}
    b(m,\theta)\leq\frac12h(m)-\frac m3h(\theta)
    -\frac{m^2\theta(1-\theta)}6.
\end{equation}
\end{lem}

\begin{proof}
For a probability vector $y=(y_0,y_1,y_2)$, splitting the
expectation in \eqref{eq:entropy-T} according to the number of
indices satisfying $\xi_j\leq t$ gives
\begin{equation}\label{eq:three-masses}
    \mathcal T(y)=\frac13\sum_{j=0}^2y_j\log y_j
    +\frac16\sum_{0\leq j<k\leq2}(y_j+y_k)\log(y_j+y_k).
\end{equation}
The coefficients are $\int_0^1(1-t)^2\,dt=1/3$ and
$\int_0^1t(1-t)\,dt=1/6$, respectively; the terms corresponding
to zero or three indices vanish.

For $m<1$, integration gives
\begin{equation}\label{eq:gap-integral}
    \int_0^{m\theta}\int_0^{m(1-\theta)}\frac{ds\,dt}{1-m+s+t}
    =-(1-m\theta)\log(1-m\theta)
    -(1-m(1-\theta))\log(1-m(1-\theta))+(1-m)\log(1-m).
\end{equation}
Substituting $y=(1-m,m\theta,m(1-\theta))$ into
\eqref{eq:three-masses}, we obtain \eqref{eq:gap} from
\eqref{eq:entropy-b} and \eqref{eq:gap-integral}.
For fixed $\theta<1$, the rectangles in \eqref{eq:gap} increase
as $m\uparrow1$, and the nonnegative integrand increases pointwise
on each rectangle. The monotone convergence theorem and continuity
of the left-hand side of \eqref{eq:gap} therefore give the identity
at $m=1$. The integral is zero if $m=0$ or $\theta=1$.

Taking $\theta=1$ in \eqref{eq:gap} yields $b(m,1)=h(m)/2$.
Since $1-m+s+t\leq1$ on the rectangle of integration, the integral
in \eqref{eq:gap} is at least $m^2\theta(1-\theta)$, proving
\eqref{eq:gap-lower}.
\end{proof}

\begin{proof}[Proof of Lemma~\ref{lem:scalarentropy}]
\emph{The range $0<r\leq\lambda$.}
Set $F_r(m)=h(m)/2+m\log r$ and $\alpha=r/(r+\lambda)$.
Since $r=\lambda\alpha/(1-\alpha)$,
\[
    F_r'(\alpha^2)=\frac12\log\frac{1-\alpha^2}{\alpha^2}+\log r
    =\log\lambda+\operatorname{arctanh}\alpha>0.
\]
By concavity, $F_r$ is increasing on $[0,\alpha^2]$. Thus, for
$0\leq m\leq\alpha^2$, Lemma~\ref{lem:gap} gives
$b(m,1)+m\log r=F_r(m)\leq F_r(\alpha^2)=U(r)$.

Suppose that $\alpha^2<m\leq r^2/(1+r^2)$ and set
$\theta=\alpha/\sqrt m$. By the Cauchy--Schwarz inequality,
$\theta\geq\sqrt{1+r^2}/(r+\lambda)\geq1/\sqrt{1+\lambda^2}
=20/29>2/3$, so $2/3<\theta<1$.
Applying the tangent-line inequality to the concave function
$m\mapsto-(1-m)\log(1-m)$ at $\alpha^2=\theta^2m$ and using
$\log m=\log(\alpha^2)-2\log\theta$, we obtain
\begin{equation}\label{eq:Fr-tangent}
    F_r(m)-F_r(\alpha^2)
    \leq m\bigl((1-\theta^2)(F_r'(\alpha^2)+1/2)+\log\theta\bigr).
\end{equation}
Combining \eqref{eq:Fr-tangent} and \eqref{eq:gap-lower}, with
$m=\alpha^2/\theta^2$, gives
\begin{equation}\label{eq:saturation}
    \frac{b(m,\theta)+m\log r-U(r)}{m}
    \leq(1-\theta^2)\left(\frac12+\log\lambda
    +\operatorname{arctanh}\alpha\right)+\log\theta
    -\frac13h(\theta)-\frac{\alpha^2(1-\theta)}{6\theta}.
\end{equation}
For fixed $\theta\in(2/3,1)$, the right-hand side of
\eqref{eq:saturation} is strictly increasing in $\alpha\in[0,1/2]$,
since its derivative is
$(1-\theta)((1+\theta)/(1-\alpha^2)-\alpha/(3\theta))>0$.
Taking $\alpha=1/2$ and using
$1/2+\log\lambda+(\log3)/2<11/10$, we obtain
\begin{equation}\label{eq:saturation2}
    \frac{b(m,\theta)+m\log r-U(r)}m
    <\frac{11}{10}(1-\theta^2)+\log\theta
    -\frac13h(\theta)-\frac{1-\theta}{24\theta}.
\end{equation}
Write $s=1-\theta\in(0,1/3)$. By \eqref{eq:log-elementary},
$-\log\theta\geq2s/(2-s)$. Convexity of $-\log s$ gives
$-\log s\geq\log5+1-5s>13/5-5s$.
Using $h(\theta)=-\theta\log\theta-s\log s$, the negative
of the right-hand side of \eqref{eq:saturation2}, divided by $s$,
is bounded below by
\[
    \frac{2s}{3(2-s)}-\frac{17s}{30}+\frac1{24(1-s)}
    =\frac{(1-3s)(10-21s)}{120(2-s)}+\frac{s^2}{24(1-s)}>0.
\]
Hence $b(m,\theta)+m\log r<U(r)$ for
$\alpha^2<m\leq r^2/(1+r^2)$, proving \eqref{eq:entropy-small-r}.

\medskip
\emph{An auxiliary bound for $1/3\leq m\leq1$.}
Let $c_0=\frac12\log(20/9)$. We claim that
\begin{equation}\label{eq:entropy-envelope}
    b\left(m,\frac1{2\sqrt m}\right)
    <\frac12h(m)-c_0m+\frac{13}{140}
    \qquad(1/3\leq m\leq1).
\end{equation}
For $\theta=1/(2\sqrt m)$, the area of the rectangle in
\eqref{eq:gap} is $(\sqrt m/2)(m-\sqrt m/2)$ and the mean of
the denominator $1-m+v+t$ is $1-m/2$. Jensen's inequality for
the reciprocal function gives
\[
    \int_0^{\sqrt m/2}\int_0^{m-\sqrt m/2}\frac{dv\,dt}{1-m+v+t}
    \geq\frac{m(2\sqrt m-1)}{2(2-m)}.
\]
Set $s=1/\sqrt m-1$. Substituting the integral bound into
\eqref{eq:gap} and using $\sqrt m=1/(1+s)$ yields
\begin{equation}\label{eq:Delta-lower}
    \frac{h(m)/2-b(m,1/(2\sqrt m))}{m}
    \geq\frac13h\left(\frac{1+s}{2}\right)
    +\frac{1-s^2}{12(1+4s+2s^2)}.
\end{equation}
As $1/3\leq m\leq1$, we have $0\leq s\leq\sqrt3-1$,
$s^2<3/5$ and $1+4s+2s^2\leq5$. By integrating the geometric
series twice, we obtain
\begin{align}
    \log2-h\left(\frac{1+s}{2}\right)
    &=\sum_{k=1}^\infty\frac{s^{2k}}{2k(2k-1)}\notag\\
    &\leq\frac{s^2}{2}+\frac{s^4}{12}+\frac{s^6}{30(1-s^2)}
    \leq\frac{s^2}{2}+\frac{2s^4}{3(1+4s+2s^2)}.
    \label{eq:binary-entropy-estimate}
\end{align}
Here the last inequality follows from $s^2<3/5$ and
$1+4s+2s^2\leq5$.
Since $\log2-3c_0>-101/200$, combining
\eqref{eq:Delta-lower} and \eqref{eq:binary-entropy-estimate}
gives
\begin{align*}
    &\frac{h(m)/2-b(m,1/(2\sqrt m))-c_0m+13/140}{m}\\
    &\quad>\frac{13}{140}(1+s)^2-\frac{101}{600}-\frac{s^2}{6}
    +\frac{3-3s^2-8s^4}{36(1+4s+2s^2)}\\
    &\quad=\frac{(1-s)(33+29s)(22s-3)^2+s^2(195+988s+56s^2)}
    {37800(1+4s+2s^2)}>0.
\end{align*}
The last inequality holds because $0\leq s<1$, and the numerator
is positive at $s=0$ and for every $s>0$. This proves
\eqref{eq:entropy-envelope}.

\medskip
\emph{The range $r\geq\lambda$.}
Set $\theta=\min(1,1/(2\sqrt m))$ for $m>0$ and $\theta=1$ for $m=0$.
For $t>0$, differentiation gives
\[
    \max_{0\leq m\leq1}\left(\frac12h(m)+m\log t\right)
    =\frac12\log(1+t^2),
\]
with equality at $m=t^2/(1+t^2)$. Taking $t=re^{-c_0}$ yields
\begin{equation}\label{eq:K-variational}
    K(r)=\frac{13}{140}+\max_{0\leq m\leq1}
    \left(\frac12h(m)+m\log r-c_0m\right).
\end{equation}
If $m\geq1/3$, then $\theta=1/(2\sqrt m)$, so
\eqref{eq:entropy-envelope} and \eqref{eq:K-variational} give
$b(m,\theta)+m\log r<K(r)$.

If $0\leq m\leq1/3$, then $m\leq\lambda^2/(1+\lambda^2)$.
Applying \eqref{eq:entropy-small-r} at $r=\lambda$ and using
$r\geq\lambda$, we obtain
\begin{equation}\label{eq:small-m-bound}
    b(m,\theta)+m\log r\leq U(\lambda)+\frac13\log\frac r\lambda.
\end{equation}
Taking $m=1/3$ in \eqref{eq:K-variational} gives
\begin{align*}
    K(r)-U(\lambda)-\frac13\log\frac r\lambda
    &\geq\frac{13}{140}+\frac12h(1/3)-\frac{c_0}{3}
    -\frac12h(1/4)+\frac1{12}\log\lambda\\
    &>0.0009>0,
\end{align*}
where we used $U(\lambda)=h(1/4)/2+(\log\lambda)/4$.
Together with \eqref{eq:small-m-bound}, this proves
\eqref{eq:entropy-large-r}.
\end{proof}

\section{Scalar estimates for the Gaussian bound}\label{sec:scalargaussian}

Throughout this section, write $x=x(r)$, $r=x^2/(1+x)$ and
$\beta=1/[x(1+x)]$. Differentiating \eqref{eq:gdef} and using
$dx/dr=(1+x)^2/(x(x+2))$, we obtain
\begin{equation}\label{eq:gprime}
    \frac{(1+r)^2g'(r)}2=D(x)+E(x),\qquad
    E(x)=\frac{x^2(1+r)}{x+2}\bigl(1-(1+\beta)e^{-\beta}\bigr).
\end{equation}

\begin{lem}\label{lem:derivative}
The function $g$ satisfies
\begin{align}
    g(r)&>\frac9{10}\left(\frac r{1+r}\right)^2
    &&(0<r\leq1/2),\label{eq:g-small}\\
    g'(r)&<\frac7{20}
    &&(1/2\leq r\leq\lambda),\label{eq:gprime-upper}\\
    D(x)+E(x)&>\frac79r-\frac{29}{240}
    &&(r\geq1/2).\label{eq:DE-lower}
\end{align}
\end{lem}

\begin{proof}
\emph{Proof of \eqref{eq:g-small}.}
Suppose $0<r\leq1/2$, so that $0<x\leq1$ and $\beta\geq1/2$.
Since $e^{(\beta-1)/2}\geq(1+\beta)/2$, we have
$(1+\beta)^2e^{-\beta}\leq4/e<3/2$. Thus
\[
    1-(1+\beta)e^{-\beta}>\frac{2\beta-1}{2(1+\beta)}.
\]
Substituting $\beta=1/[x(1+x)]$ into the formula for $E(x)$
in \eqref{eq:gprime} gives $E(x)/r>(1-x)/2$.
Moreover, for $0<x\leq1$,
\[
    D(x)-\frac{x^2(x+5)}{10(1+x)}
    =\frac15\int_0^x\frac{t^2(1-t)}{(1+t)^2}\,dt\geq0.
\]
Since $r=x^2/(1+x)$, it follows that
$(D(x)+E(x))/r>1-2x/5$. Now
\[
    1-\frac{2x}{5}-\frac9{10(1+r)}
    =\frac{(1-x)(4x^2-2x+1)}{10(1+x+x^2)}\geq0.
\]
By \eqref{eq:gprime}, we obtain $g'(r)>9r/(5(1+r)^3)$.
Integrating from zero to $r$, with $g(0)=0$, proves \eqref{eq:g-small}.

\medskip
\emph{Proof of \eqref{eq:gprime-upper}.}
Suppose $1/2\leq r\leq\lambda$, so that $x\geq1$.
Using $e^t>1+t$ for $t>0$ and \eqref{eq:log-elementary}, we obtain
\[
    1-(1+\beta)e^{-\beta}=\int_0^\beta te^{-t}\,dt
    <\beta-\log(1+\beta)<\frac{\beta^2}{2+\beta}.
\]
By \eqref{eq:gprime},
\begin{equation}\label{eq:E-upper}
    E(x)<\frac{1+x+x^2}{(1+x)^3(x+2)(2+\beta)}
    \leq\frac1{10(1+x)}\leq\frac1{10r+15}.
\end{equation}
On clearing denominators, the second inequality in \eqref{eq:E-upper}
is equivalent to $(x-1)(2x^3+x-2)\geq0$; the last follows from
$x-r=x/(1+x)\geq1/2$.

The function $r\mapsto D(x(r))$ is convex, since its derivative
$(1+x)/(2+x)$ is increasing. At the endpoints of $[1/2,\lambda]$,
we have
$D(1)=1-\log2<37/120$ and
$D(x(\lambda))<1.677-\log(2.677)<52/75$.
For the latter bound, use $x(\lambda)<1.677$, which follows from
$(1.677)^2/(1+1.677)>\lambda$, and the monotonicity of $D$.
The chord joining the two endpoint bounds gives
\begin{equation}\label{eq:D-upper}
    D(x)\leq\frac7{10}r-\frac1{24}\qquad(1/2\leq r\leq\lambda).
\end{equation}
For $r\geq1/2$, direct algebra gives
\[
    \frac7{40}(1+r)^2-\left(\frac7{10}r-\frac1{24}+\frac1{10r+15}\right)
    =\frac{(84r-79)^2+59+1764(r-1)^2(2r-1)}{10080(2r+3)}>0.
\]
Consequently, \eqref{eq:E-upper} and \eqref{eq:D-upper} imply
$D(x)+E(x)<7(1+r)^2/40$. Inequality \eqref{eq:gprime-upper}
now follows from \eqref{eq:gprime}.

\medskip
\emph{Proof of \eqref{eq:DE-lower}.}
Suppose $r\geq1/2$, so that $x\geq1$ and $\beta\leq1/2$.
Since $e^{-t}>1-t$ for $t>0$,
\[
    1-(1+\beta)e^{-\beta}>\frac{\beta^2}{2}-\frac{\beta^3}{3}.
\]
As $(1+\beta)(1-2\beta/3)\geq1$, substitution into
\eqref{eq:gprime} gives
\begin{equation}\label{eq:E-lower}
    E(x)>\frac{x}{2(1+x)^2(x+2)}>\frac1{2(r+3)^2},
\end{equation}
where the last inequality follows from
\[
    \frac{x(r+3)^2}{(1+x)^2(x+2)}-1
    =\frac{(x-1)(x^2+3x+3)+1}{(1+x)^4(x+2)}>0.
\]
By the arithmetic--geometric mean inequality,
$r+3+125/(2(r+3)^2)\geq15/2$. Thus \eqref{eq:E-lower} gives
$126E(x)+r>r+125/(2(r+3)^2)\geq9/2$, or equivalently
\begin{equation}\label{eq:E-affine}
    E(x)>\frac1{28}-\frac r{126}.
\end{equation}
For the convex function $r\mapsto D(x(r))$, the tangent line at
$r=64/33$, corresponding to $x=8/3$, gives
\begin{equation}\label{eq:D-affine}
    D(x)\geq\frac{11}{14}r+\frac87-\log(11/3).
\end{equation}
Adding \eqref{eq:E-affine} and \eqref{eq:D-affine}, and using
$33/28-\log(11/3)>-29/240$, yields \eqref{eq:DE-lower}.
\end{proof}

\begin{lem}\label{lem:anchor}
We have
\begin{equation}\label{eq:g-lambda}
    g(\lambda)>\frac{33}{112}.
\end{equation}
\end{lem}

\begin{proof}
To bound $g(\lambda)$ from below, consider
$\Phi(x)-D(x)/(1+\lambda)$ on $(0,x(\lambda)]$.
Its derivative is
\[
    \frac{x}{1+x}\left(\frac{21}{41}-\frac{x}{1+x}e^{-\beta}\right)>0,
\]
since $\frac{x}{1+x}e^{-\beta}=(1+\beta)e^{-\beta}\frac r{1+r}
<\frac r{1+r}\leq\frac{21}{41}$ on this interval.
As $5/3<x(\lambda)$, applying \eqref{eq:phi-g} at $r=\lambda$
and then \eqref{eq:phi} at $x=5/3$ yields
\begin{align}
    g(\lambda)&>2\left(\Phi(5/3)-\frac{20}{41}D(5/3)\right)\notag\\
    &=2\left(\frac53(1-e^{-9/40})+\int_{9/40}^\infty\frac{e^{-t}}t\,dt
    -\frac{100}{123}-\frac{21}{41}\log(8/3)\right).
    \label{eq:anchor-expint}
\end{align}
The fixed numerical bounds needed in \eqref{eq:anchor-expint} are
\begin{equation}\label{eq:anchor-numerics}
    e^{-9/40}<0.79852,\qquad
    \int_{9/40}^\infty\frac{e^{-t}}t\,dt>1.12735,\qquad
    \log(8/3)<0.98083.
\end{equation}
For the integral in \eqref{eq:anchor-numerics}, the alternating
series for the exponential integral gives
(see \cite[Eq.~(6.6.2)]{DLMF})
\[
    \int_\beta^\infty\frac{e^{-t}}t\,dt
    >-\gamma-\log\beta+\beta-\frac{\beta^2}{4}
    +\frac{\beta^3}{18}-\frac{\beta^4}{96}
    \qquad(0<\beta\leq1).
\]
Here $\gamma$ is Euler's constant, and the standard bound
$\gamma<\sum_{k=1}^5 1/k-\log5-1/10+1/300<0.57725$
follows from the integer values of the digamma function and its
asymptotic expansion with a signed remainder;
see \cite[Eqs.~(5.4.14) and (5.11.2), \S~5.11(ii)]{DLMF}.
Taking $\beta=9/40$ gives the middle bound in
\eqref{eq:anchor-numerics}. The other two fixed bounds follow
from the Taylor series for the exponential and \eqref{eq:logseries}.
Substituting \eqref{eq:anchor-numerics} into \eqref{eq:anchor-expint}
gives
\[
    g(\lambda)>2\left(\frac53(1-0.79852)+1.12735
    -\frac{100}{123}-\frac{21}{41}\cdot0.98083\right)
    >0.2955>\frac{33}{112}.
\]
\end{proof}

\begin{proof}[Proof of Lemma~\ref{lem:scalargaussian}]
\emph{The range $0<r\leq\lambda$.}
Put $\alpha=r/(r+\lambda)\leq1/2$. Substituting
$r=\lambda\alpha/(1-\alpha)$ into \eqref{eq:UK} gives
\begin{equation}\label{eq:U-representation}
    \frac{U(r)}{\alpha^2}=\log\lambda+\operatorname{arctanh}\alpha
    +\frac12\int_0^1\frac{dt}{1-t\alpha^2}.
\end{equation}
Indeed, $-\log(1-\alpha^2)/\alpha^2=\int_0^1(1-t\alpha^2)^{-1}\,dt$.
The right-hand side of \eqref{eq:U-representation} is convex in
$\alpha\in[0,1/2]$, with its value at zero given by continuity.
The chord between the endpoint values gives
\[
    \frac{U(r)}{\alpha^2}\leq\log\lambda+\frac12
    +\alpha\bigl(5\log2-3\log(3/2)-1\bigr).
\]
Using $\log\lambda<1/20$ and $5\log2-3\log(3/2)-1<5/4$, we obtain
\begin{equation}\label{eq:cubic}
    U(r)<\alpha^2\left(\frac{11}{20}+\frac54\alpha\right).
\end{equation}
For $0<r\leq1/2$, we have $\alpha\leq10/31$ and
$\alpha(1+r)/r\leq30/31$. Consequently,
\begin{equation}\label{eq:C0-small}
    \frac{\alpha^2(11/20+5\alpha/4)}{(r/(1+r))^2}
    \leq\left(\frac{30}{31}\right)^2\left(\frac{11}{20}+\frac{25}{62}\right)
    <\frac9{10}.
\end{equation}
It follows from \eqref{eq:cubic}, \eqref{eq:C0-small} and
\eqref{eq:g-small} that $U(r)<g(r)$ on $(0,1/2]$.

For $1/2\leq r\leq\lambda$, integrating \eqref{eq:gprime-upper}
from $r$ to $\lambda$ and using \eqref{eq:g-lambda} gives
\begin{equation}\label{eq:g-affine}
    g(r)>\frac{33}{112}-\frac7{20}(\lambda-r)
    =\frac7{20}r-\frac{51}{700}.
\end{equation}
By \eqref{eq:cubic}, it suffices to show that
$H(r):=\alpha^2(11/20+5\alpha/4)-7r/20+51/700<0$.
Since $d\alpha/dr=(1-\alpha)^2/\lambda$, we have
\[
    H'(r)+\frac7{20}=\frac{\alpha(1-\alpha)^2(22+75\alpha)}{20\lambda}.
\]
The logarithm of the right-hand side is concave in $\alpha\in(0,1)$.
At $\alpha=1/2$, the right-hand side is $17/48>7/20$.
Since $\alpha$ is increasing in $r$, the set on which $H'(r)\geq0$
is an interval containing $\lambda$. Thus the maximum of $H$ on
$[1/2,\lambda]$ is attained at one of the endpoints.
By \eqref{eq:C0-small},
$H(1/2)<1/10-143/1400<0$, and
$H(\lambda)=47/160-33/112<0$. Hence $H(r)<0$ throughout the interval,
which proves $U(r)<g(r)$ by \eqref{eq:cubic} and \eqref{eq:g-affine}.

\medskip
\emph{The range $r\geq\lambda$.}
By \eqref{eq:UK}, \eqref{eq:gprime} and \eqref{eq:DE-lower},
\begin{equation}\label{eq:gK-derivative}
    (g-K)'(r)>G(r):=\frac{(14/9)r-29/120}{(1+r)^2}
    -\frac{9r}{20+9r^2}.
\end{equation}
We claim that
\begin{equation}\label{eq:G-integral}
    \int_\lambda^rG(t)\,dt\geq0\qquad(r\geq\lambda).
\end{equation}
Multiplying $G$ by its positive denominator gives the cubic
\begin{equation}\label{eq:G-numerator}
    (1+r)^2(20+9r^2)G(r)=5r^3-\frac{807}{40}r^2+\frac{199}{9}r-\frac{29}{6}.
\end{equation}
The cubic in \eqref{eq:G-numerator} has signs $-,+,-,+$ at
$0,\lambda,9/4,7/3$, respectively. It therefore has three distinct
real zeros, one in each of $(0,\lambda)$, $(\lambda,9/4)$ and
$(9/4,7/3)$. Denote the largest zero by $r_*$. By the sign of
$G$, the minimum of $r\mapsto\int_\lambda^rG(t)\,dt$ on
$[\lambda,\infty)$ is attained at either $\lambda$ or $r_*$.

The cubic in \eqref{eq:G-numerator} is increasing on $[9/4,7/3]$:
its derivative at $9/4$ is $1307/180>0$, and its second derivative is
$30r-807/20>0$ on this interval. Its value at $9/4$ is negative,
and the denominator in \eqref{eq:G-numerator} is increasing for
$r>0$. Hence for $9/4\leq r\leq r_*$,
\[
    G(r)\geq G(9/4)=-\frac{1022}{2659215}>-\frac1{1000}.
\]
Integrating the expression for $G$ in \eqref{eq:gK-derivative} gives
\begin{align*}
    \int_\lambda^{9/4}G(t)\,dt
    &=\frac{14}{9}\log\frac{65}{41}
      +\frac{647}{360}\left(\frac4{13}-\frac{20}{41}\right)
      -\frac12\log\frac{26225}{11969}\\
    &>0.0009.
\end{align*}
Since $r_*<7/3$, we conclude that
\[
    \int_\lambda^{r_*}G(t)\,dt
    >0.0009-\frac1{1000}\left(\frac73-\frac94\right)>0.
\]
This proves \eqref{eq:G-integral}. Integrating \eqref{eq:gK-derivative}
and using \eqref{eq:G-integral}, we obtain
\begin{equation}\label{eq:gK-minimum}
    g(r)-K(r)\geq g(\lambda)-K(\lambda)\qquad(r\geq\lambda).
\end{equation}
Finally, by \eqref{eq:UK},
$K(\lambda)=13/140+\frac12\log(11969/8000)<0.2943<33/112$.
Combining \eqref{eq:g-lambda} and \eqref{eq:gK-minimum}
gives $g(r)>K(r)$ for every $r\geq\lambda$.
\end{proof}

\end{document}